\documentclass[11pt]{article}

\usepackage{microtype}
\usepackage[a4paper,margin=30mm]{geometry}
\usepackage{amsmath,amssymb,amsthm,mathtools}
\usepackage{booktabs,tabularx,array}
\usepackage{enumitem}
\usepackage{tikz}
\usepackage[noadjust]{cite}
\usepackage[hidelinks]{hyperref}
\usepackage[nameinlink,capitalise,noabbrev]{cleveref}

\hypersetup{
pdftitle={On graphs with maximum total $k$-clique isolation number},
pdfauthor={Gang Zhang},
pdfsubject={A characterization of graphs with maximum total k-clique isolation number}
}

\usetikzlibrary{arrows.meta,positioning,fit}

\newtheorem{theorem}{Theorem}[section]
\newtheorem{lemma}[theorem]{Lemma}

\newtheorem{corollary}[theorem]{Corollary}
\newtheorem{problem}[theorem]{Problem}

\theoremstyle{definition}

\theoremstyle{remark}

\newcommand{\Ek}{\mathcal{E}_k}
\newcommand{\itk}[1]{\iota_t(#1,k)}
\newcommand{\Kfree}{\ensuremath{K_k}\nobreakdash-free}
\newcommand{\order}[1]{|V(#1)|}

\newcommand{\eq}{=}

\setlist[itemize]{leftmargin=*,itemsep=2pt,topsep=4pt}
\setlist[enumerate]{leftmargin=*,itemsep=3pt,topsep=4pt}
\allowdisplaybreaks

\title{On graphs with maximum total $k$-clique isolation number}
\author{ {Wei Xiao\,$^\text{a}$, Gang Zhang\,$^\text{a,b,}$\footnotemark[1]}\vspace{2mm}\\
\small  $^\text{a}$\,School of Mathematics and Statistics, Minnan Normal University,\\
\small  Zhangzhou, Fujian 363000, P.R. China\\
\small  $^\text{b}$\,Fujian Key Laboratory of Granular Computing and Applications, Minnan Normal University,\\
\small  Zhangzhou, Fujian 363000, P.R. China\\
}
\date{}

\begin{document}

\renewcommand{\thefootnote}{\fnsymbol{footnote}}
\footnotetext[1]{Corresponding author.\\
\hangindent=1.8em \textit{E-mail addresses:} \texttt{wxiaomath@126.com} (W. Xiao), \texttt{gzh\_ang@163.com} (G. Zhang).}

\maketitle

\begin{abstract}
Let \(k\ge 1\) be an integer. A set \(D\subseteq V(G)\) is a total
\(k\)-clique isolating set of a graph \(G\) if \(G[D]\) has no isolated
vertices and \(G-N_G[D]\) contains no \(k\)-clique, where \(N_G[D]\)
denotes the closed neighborhood of \(D\) in $G$. The total \(k\)-clique isolation
number of $G$, denoted by \(\itk{G}\), is the minimum cardinality of a total
\(k\)-clique isolating set of $G$. If \(G\) has no isolated vertices, then \(\iota_t(G,1)\) coincides with its total domination number. Recently, Boyer, Goddard and Henning proved that if $G \ncong C_7$ is a connected graph of order $n \geq 4$, then $\iota_t(G,2) \leq \frac{n}{2}$, and Chen, Chen and Cui subsequently characterized the graphs that achieve this bound. For $k \geq 3$, Cao, An and Wu established that every connected graph $G$ of order $n \geq k+2$ satisfies \(\itk{G}\le \frac{2n}{k+2}\). In this paper, we provide a complete characterization of the graphs attaining equality.
\end{abstract}



\section{Introduction}

All graphs considered in this paper are finite, simple, and undirected.
For a graph \(G\), we denote its vertex set and edge set by
\(V(G)\) and \(E(G)\), respectively.
For a vertex \(v\in V(G)\), let \(N_G(v)\) denote its open neighborhood,
\(N_G[v]=N_G(v)\cup\{v\}\) its closed neighborhood, and
\(d_G(v)=|N_G(v)|\) its degree.
For a set \(S\subseteq V(G)\), let
\(N_G[S]=\bigcup_{v\in S}N_G[v]\).
We denote by \(G[S]\) the subgraph of \(G\) induced by \(S\),
and write \(G-S=G[V(G)\setminus S]\).
In particular, we abbreviate \(G-\{v\}\) to \(G-v\) for \(v\in V(G)\). Let \(\mathcal{C}(G)\) be the set of all components of \(G\). When the graph is clear from the context, we may omit
the subscript \(G\) in the notation above.
Let \(K_n\), \(P_n\), and \(C_n\) denote the complete graph,
the path, and the cycle of order \(n\), respectively,
and let \(K_n-e\) denote the graph obtained from \(K_n\)
by deleting a single edge. For a positive integer \(k\), a subgraph isomorphic to \(K_k\) is called a \(k\)-clique, and a graph containing no \(k\)-clique is called \Kfree.

Caro and Hansberg \cite{CaroHansberg} introduced the concept of graph isolation as a
generalization of domination. For a family \(\mathcal F\) of graphs,
a set \(D\subseteq V(G)\) is \emph{\(\mathcal F\)-isolating} in a graph $G$ if
\(G-N_G[D]\) contains no member of \(\mathcal F\) as a subgraph. Borg, Fenech and Kaemawichanurat \cite{BFK,Borg&Fenech2022}, and Chen, Cui and Zhong \cite{Chen2025} studied the special case \(\mathcal F=\{K_k\}\). The minimum cardinality of a \(\{K_k\}\)-isolating set of \(G\) is called
the \emph{\(k\)-clique isolation number} of \(G\), denoted by \(\iota(G,k)\). An \(\mathcal F\)-isolating set \(D\) is a \textit{total \(\mathcal F\)-isolating set} if \(G[D]\) has no isolated vertices, or equivalently, if every vertex of $D$ has a neighbor in $D$. When \(\mathcal F=\{K_k\}\), we refer to such a set as a \emph{total \(k\)-clique isolating set} and denote the minimum cardinality by \(\itk G\), the \emph{total \(k\)-clique isolation number} of \(G\). The empty set is permitted, so \(\itk G=0\) exactly when \(G\) is \Kfree. Let $\gamma(G)$ and $\gamma_t(G)$ denote the classical domination number and total domination number of $G$, respectively. Note that \(\iota(G,1)=\gamma(G)\) for every graph \(G\), and \(\iota_t(G,1)=\gamma_t(G)\) for every graph \(G\) without isolated vertices. For further results on generalizations of $k$-clique isolation, we refer the reader to \cite{Borg2023,Borg2024}.

In 1980, Cockayne, Dawes, and Hedetniemi \cite{Cockayne1980} proved that if $G$ is a connected graph of order $n \geq 3$, then $\gamma_t(G) \leq \frac{2n}{3}$. In 2000, Brigham, Carrington, and Vitray \cite{Brigham2000} characterized the connected graphs attaining equality in this bound. The parameter \(\iota_t(G,2)\), known as the total isolation number, has also been studied under the name of the total vertex-edge domination number \cite{BoutrigChellali,Sahin2020,Chellali2024}. Recently, Boyer, Goddard and Henning \cite{BGH} showed that \(\iota_t(G,2)\le \frac{n}{2}\) for every connected graph of order \(n\ge 4\) other than the cycle of order seven. The corresponding equality cases were subsequently classified by Chen, Chen, and Cui \cite{CCC}. For \(k\ge 3\), Cao, An and Wu established the following sharp upper bound.

\begin{theorem}[Cao, An and Wu \cite{CAW}]\label{thm:bound}
Let \(k\ge 3\) be an integer. If \(G\) is a connected graph of order
\(n\ge k+2\), then
\[
\itk G\le \frac{2n}{k+2}.
\]
\end{theorem}

\begin{figure}[htbp]
	\centering
	\begin{tikzpicture}[
		scale=1.12, transform shape,
		x=8.6mm,y=7.7mm,
		vertex/.style={circle,draw,fill=white,inner sep=1.55pt},
		corevertex/.style={vertex,fill=black,inner sep=1.7pt},
		every path/.style={line width=.53pt},
		every label/.style={font=\small,inner sep=2pt}
		]
		\foreach \i in {1,2,3}{
			\begin{scope}[xshift={3.6*(\i-1)*8.6mm}]
				\node[corevertex,label=below:$x_{\i}$] (x\i) at (0,0) {};
				\node[vertex,label=left:$s_{x_{\i}}$] (s\i) at (0,1.20) {};
				\node[vertex] (a\i) at (0,2.18) {};
				\node[vertex] (b\i) at (1.33,2.18) {};
				\node[vertex] (c\i) at (.665,3.14) {};
				
				\draw (x\i)--(s\i)--(a\i)--(b\i)--(c\i)--(a\i);
				
				\node[font=\small,anchor=west,inner sep=2pt]
				at (1.43,2.55) {$Q_{x_{\i}}$};
			\end{scope}
		}
		
		\draw[dashed] (s2)--(b2);
		\draw[dashed] (s3)--(b3);
		
		\draw[dashed] (s3)
		.. controls +(-0.55,0.65) and +(-0.85,0.45)
		.. (c3);
		
		\draw (x1)--(x2)--(x3);
		
	\end{tikzpicture}
	\caption{A graph \(G \in \mathcal{E}_3\) with a path on three vertices as its core. The dashed edges are optional.}
	\label{fig:family}
\end{figure}
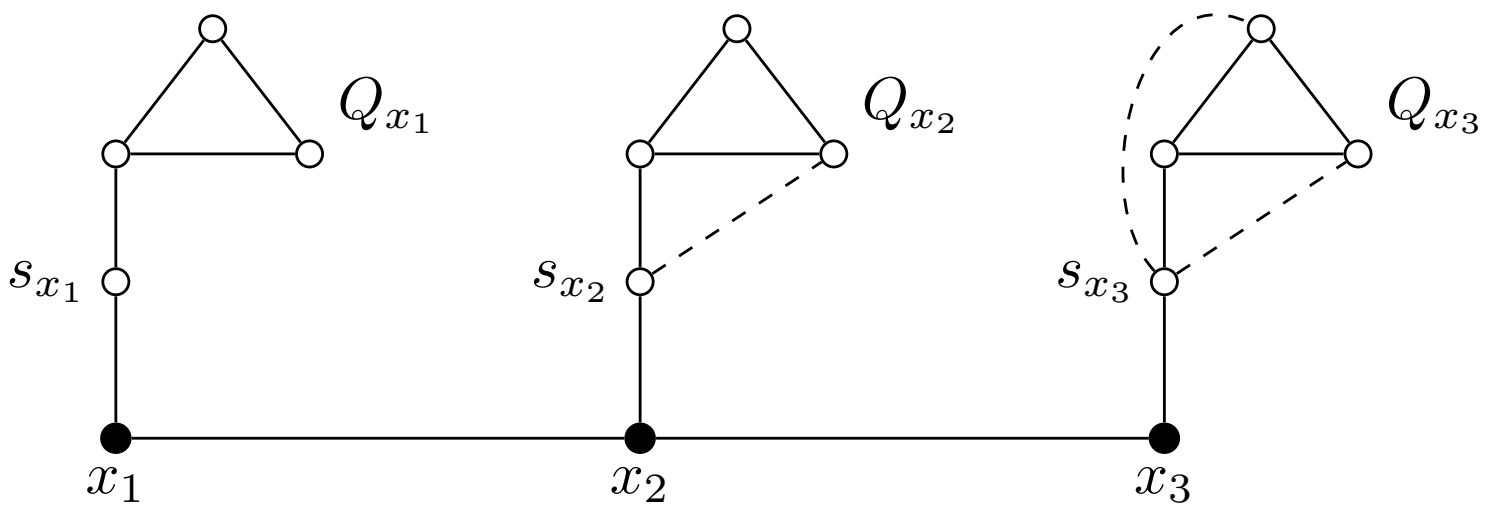

To characterize the graphs attaining equality, let \(F\) be a connected graph. For
each \(x\in V(F)\), take a new vertex \(s_x\) and a new copy \(Q_x\)
of \(K_k\), with all the new vertex sets pairwise disjoint. Add the
edge \(xs_x\) and join \(s_x\) to a nonempty subset of \(V(Q_x)\).
No other edges are added. Let \(\Ek\) be the family of all graphs $G$
obtained in this way. We call \(F\) the \emph{core},
\(G[\{x,s_x\}\cup V(Q_x)]\) the \emph{constituent} at \(x\), and
\(x\) and \(s_x\) the \emph{connecting vertex} and \emph{support
vertex} of the constituent at $x$ in $G$, respectively. See Figure~\ref{fig:family} for an illustration of the construction when \(k=3\) and $F \cong P_3$.

\begin{theorem}\label{thm:main}
Let \(k\ge3\) be an integer and let \(G\) be a connected graph of
order \(n\). Then \(\itk G=\frac{2n}{k+2}\) if and only if one of
the following holds:
\begin{enumerate}[label=\textup{(\roman*)}, leftmargin=2.8em, itemsep=0pt, parsep=0pt]
	\item \(n=k+2\) and \(G\) contains a \(k\)-clique.
	\item \(n>k+2\) and \(G\in\Ek\).
\end{enumerate}
\end{theorem}

In particular, equality can hold only if \(k+2\) divides \(n\). Section~\ref{sec:prelim} establishes several auxiliary results, and Section~\ref{sec:proof} presents the proof of Theorem~\ref{thm:main} by induction on \(n\).

\section{Preliminaries}\label{sec:prelim}

Throughout the remainder of the paper, we fix \(k\ge3\) and put
\(\alpha=\frac{2}{k+2}\). Call a connected graph \emph{exceptional} if it
contains a \(k\)-clique and has order at most \(k+1\). Thus, an
exceptional graph must have order \(k\) or \(k+1\). By Theorem~\ref{thm:bound}
and the value on \Kfree{} graphs, every connected nonexceptional
graph \(H\) satisfies \(\itk H\le\alpha\order H\).

For a connected graph \(H\) and a vertex \(x\in V(H)\), let
\(\eta(H,x)\) be the minimum cardinality of a set \(X\subseteq V(H)\)
such that \(x\in X\), \(H-N_H[X]\) is \Kfree, and every vertex of
\(X\setminus\{x\}\) has a neighbor in \(X\). Thus, when $X$ is used
as part of a total $k$-clique isolating set of a larger graph,
$x$ is the only vertex that may require a selected
neighbor outside $H$.

\begin{lemma}\label{lem:small}
Let \(H\) be a connected graph of order at most \(k+2\) containing a
\(k\)-clique. Then \(\itk H=2\). For every \(x\in V(H)\),
\(\eta(H,x)\le 2\), with equality if and only if
\[
\order H=k+2,\qquad d_H(x)=1,\qquad H-N_H[x]\cong K_k.
\]
There is at most one vertex of \(H\) satisfying these conditions.
\end{lemma}

\begin{proof}
	The two ends of any edge in a $k$-clique of $H$ form a total
	$k$-clique isolating set, since their closed neighborhood contains
	the entire $k$-clique and hence leaves at most two vertices.
	Conversely, since $H$ contains a $k$-clique, every total
	$k$-clique isolating set of $H$ is nonempty and thus has size at least
	two. Hence, we have $\itk H=2$.
	
	Fix $x\in V(H)$. By definition, $\eta(H,x)=1$ if and only if $H-N_H[x]$ is \Kfree. Otherwise, if $H-N_H[x]$ contains a $k$-clique, then by the connectedness and order of $H$,
	\[
	2\le |N_H[x]|\le \order H-k\le 2.
	\]
	Consequently, equality holds throughout, giving
	$\order H=k+2$, $d_H(x)=1$, and $H-N_H[x]\cong K_k$.
	These conditions also suffice for $\eta(H,x)>1$.
	Let $y$ be the unique neighbor of $x$ in $H$.
	By connectedness, $y$ has a neighbor in $H-N_H[x]$, so
	$H-N_H[\{x,y\}]$ has at most $k-1$ vertices.
	Thus, $\{x,y\}$ is admissible for $\eta(H,x)$, and hence
	$\eta(H,x)=2$.
	
	Finally, $d_H(y)\ge 2$, and every vertex outside $N_H[x]$
	has degree at least $k-1\ge 2$.
	Thus, $x$ is the unique leaf of $H$ and consequently the only
	vertex attaining $\eta(H,x)=2$.
\end{proof}

\begin{lemma}\label{lem:family}
Let \(H\in\Ek\) have core \(F\) of order \(q\). Then
\(\itk H=2q\). Moreover,
\[
\eta(H,v)=
\begin{cases}
	2q,&v\in V(F),\\
	2q-1,&v\in V(H)\setminus V(F).
\end{cases}
\]
\end{lemma}

\begin{proof}
For each $x\in V(F)$, let $B_x=\{x,s_x\}\cup V(Q_x)$ and $U_x=B_x\setminus\{x\}$. Let $D$ be a total $k$-clique isolating set of $H$. Since $Q_x\cong K_k$ and $N_H[V(Q_x)]=U_x$, we have $D\cap U_x\ne\emptyset$ for every $x\in V(F)$. As $H[D]$ has no isolated vertices and every vertex of $U_x$ has all its neighbors in $B_x$, it follows that $|D\cap B_x|\ge 2$. Since the sets $B_x$ partition $V(H)$, we obtain $\iota_t(H,k)\ge 2q$. Conversely, let
\[
D_H=\bigcup_{x\in V(F)}\{x,s_x\}.
\]
Since $xs_x\in E(H)$ for every $x\in V(F)$,
the graph $H[D_H]$ has no isolated vertices.
Moreover, $N_H[D_H]$ contains all connecting and support
vertices and at least one vertex of each $Q_x$.
Every component of $H-N_H[D_H]$ is contained
in some $Q_x$ and has order at most $k-1$,
so $H-N_H[D_H]$ is \Kfree.
Then $D_H$ is a total $k$-clique isolating set of $H$,
yielding that $\iota_t(H,k)=2q$.

Let $X\subseteq V(H)$ be admissible for $\eta(H,v)$. If $v\in V(F)$, then the preceding lower-bound argument gives
$|X\cap B_x|\ge 2$ for every $x\in V(F)$,
yielding $\eta(H,v)\ge 2q$.
Since $D_H$ contains $v$ and is admissible for $\eta(H,v)$,
we obtain $\eta(H,v)=2q$. Now suppose that $v\in U_x$ for some $x\in V(F)$.
Since $v\in X$, we have $|X\cap B_x|\ge 1$,
whereas $|X\cap B_y|\ge 2$ for every
$y\in V(F)\setminus\{x\}$.
Consequently, $\eta(H,v)\ge 2q-1$.
For the reverse inequality, let
\[
X_v=(D_H\setminus\{x,s_x\})\cup\{v\}.
\]
Every vertex of $X_v\setminus\{v\}$ has a neighbor in $X_v$.
Since all connecting vertices other than $x$ belong to $X_v$, it is clear that every component of $H-N_H[X_v]$ is contained in a single $B_y$.
For each $x \neq y \in V(F)$, the inclusion $\{y,s_y\}\subseteq X_v$
ensures that at most $k-1$ vertices of $B_y$ remain in
$H-N_H[X_v]$.
If $v=s_x$, then $N_H[v]$ contains both $x$ and $s_x$
and meets $V(Q_x)$.
If $v\in V(Q_x)$, then $N_H[v]$ contains all of $V(Q_x)$.
In either case, at most $k-1$ vertices of $B_x$ remain in
$H-N_H[X_v]$, since $k\ge 3$.
Thus, $H-N_H[X_v]$ is \Kfree, and $X_v$ is admissible
for $\eta(H,v)$.
As $|X_v|=2q-1$, we conclude that $\eta(H,v)=2q-1$.
\end{proof}

The next lemma allows us to extend the structural characterization from a spanning subgraph to the original graph. We say that two graphs \textit{have the same \(k\)-cliques} if the same sets of vertices induce copies of \(K_k\) in both graphs.

\begin{lemma}\label{lem:extra}
Let \(H\) be a spanning subgraph of \(G\) with the same \(k\)-cliques
as \(G\). Suppose \(H\in\Ek\) with a core of order \(q\ge2\).
If \(\itk G=2q\), then \(G\in\Ek\).
\end{lemma}

\begin{proof}
	Use the notation of Lemma~\ref{lem:family} for \(H\) and the set
	\(D_H\). Every \(k\)-clique of \(H\), and hence of \(G\), is
	contained in the core or in some \(U_x\). Edges between core vertices
	or from \(s_x\) to \(Q_x\) are allowed in the construction of \(\Ek\). We show that every other possible added edge yields a smaller total \(k\)-clique isolating set in \(G\).
	
	Suppose first that a vertex of $Q_x$ is joined by an
	added edge to a vertex of $D_H\setminus\{s_x\}$.
	Let $D\eq D_H\setminus\{s_x\}$. The vertex
	\(x\) has a selected core neighbor because \(q\ge2\). Moreover,
	\(s_x\in N_G[x]\), and the added edge ensures that $N_G[D]$ contains at least one vertex of $Q_x$. Thus, at most $k-1$ vertices of $U_y$ lie outside $N_G[D]$ for every core vertex $y$. Since $G$ and $H$ have the same \(k\)-cliques, $G-N_G[D]$ is \Kfree.
	
	Next, suppose that $s_x$ is joined by an added edge to a vertex of $D_H\setminus\{x,s_x\}$. Let $D=D_H\setminus\{x\}$. The added edge ensures that $s_x$ has a neighbor in $D$, while all other vertices of $D$ retain their selected neighbors.
	Since $x$ is adjacent to $s_x$, all core vertices are contained in $N_G[D]$.
	Furthermore, $D$ contains every support vertex,
	and hence $G-N_G[D]$ is \Kfree.
	
	The only remaining possibility is an added edge $z_1z_2$,
	where $z_1\in V(Q_x)$ and $z_2\in U_y$ for distinct $x,y\in V(F)$. Let $D=(D_H\setminus\{x,s_x,y,s_y\})\cup\{z_1,z_2\}$.
	Since $z_1z_2\in E(G)$ and all other selected pairs remain
	unchanged, $G[D]$ has no isolated vertices.
	In particular, $N_G[\{z_1,z_2\}]$ meets every $k$-clique
	contained in $U_x\cup U_y$. For every $w\in V(F)\setminus\{x,y\}$, both $w$ and $s_w$
	belong to $D$, so at most $k-1$ vertices of $B_w$ lie outside $N_G[D]$. The only connecting and support vertices that may lie outside $N_G[D]$ are $x,s_x,y,s_y$. By the exclusion of the preceding cases, the remaining vertices among them induce in $G$ a subgraph of the
	path $s_xxys_y$. Since $k \geq 3$, $G-N_G[D]$ is \Kfree.
	
	In each case, $D$ is a total $k$-clique isolating set
	of $G$ with $|D|\le 2q-1$, contradicting $\itk G=2q$.
	Therefore, $G\in\Ek$.
\end{proof}


\section{Proof of Theorem~\ref{thm:main}}\label{sec:proof}

Recall that \(\alpha=\frac{2}{k+2}\). If \(G\in\Ek\), then Lemma~\ref{lem:family} gives
\(\itk G=\alpha\order G\). If \(\order G \leq k+2\), then by
Lemma~\ref{lem:small} and the total $k$-clique isolation number of \Kfree{} graphs, we obtain the
claimed equivalence. So, it only suffices to prove necessity for
\(n \eq |V(G)|>k+2\). We proceed by induction on \(n\), and assume that
\[
\itk G=\alpha n.
\]
We shall prove $G \in \Ek$. In particular, \(G\) contains a \(k\)-clique.

In the proof, a connected graph \(H\) is called \emph{extremal} if \(\itk H=\alpha\order {H}\). Let \(H\) be an extremal graph of smaller order than \(G\). Since \(H\) is neither \(K_k\)-free nor exceptional, we have \(\order{H}\ge k+2\). Suppose first that \(\order{H}=k+2\). Clearly, \(\itk H=2\). By Lemma~\ref{lem:small}, we have \(\eta(H,u)\le 2\) for every \(u\in V(H)\),
with equality if and only if \(u\) is a leaf and \(H-N_H[u]\cong K_k\).
Moreover, there is at most one such vertex $u$. If equality
occurs, then \(H\) obviously belongs to \(\Ek\), with
this vertex as its unique core. Suppose that \(\order{H}>k+2\). The induction hypothesis
implies that \(H\in\Ek\). By
Lemma~\ref{lem:family}, for any construction of
\(H\) in \(\Ek\) with core \(F\), we have
\[
\eta(H,u)=
\begin{cases}
	\itk H, & u\in V(F),\\
	\itk H-1, & u\notin V(F).
\end{cases}
\]
Consequently, in both cases,
\begin{equation}\label{eq:rooted-bound}
	\eta(H,u)\le\itk H
	\quad\text{for every }u\in V(H).
\end{equation}
Furthermore, whenever equality holds for some
vertex, \(H\) admits a construction in \(\Ek\)
whose core consists precisely of the vertices
attaining equality.

\medskip
\noindent\textbf{Case 1. A vertex in a \texorpdfstring{\(k\)}{k}-clique of $G$ has degree at least \texorpdfstring{\(k+1\)}{k+1}.}
\medskip

Let \(v\) be such a vertex of $G$. Set \(d=d_G(v)\) and \(X=N_G[v]\).
Each component of \(G-X\) has at least one neighbor in \(N_G(v)\).
We distinguish three cases according to the exceptional components
of \(G-X\).

\medskip
\textbf{Subcase 1.1.} There is no exceptional component of \(G-X\).
\medskip

For any neighbor \(w\) of \(v\), the set \(\{v,w\}\) together
with minimum total \(k\)-clique isolating sets in the components
of \(G-X\) is a total \(k\)-clique isolating set in \(G\).
Indeed, \(v\) dominates all vertices of \(X\), and any surviving
clique must be contained in one component. Therefore, by Theorem \ref{thm:bound} and the observation at the beginning of Section \ref{sec:prelim}, we have
\begin{equation}\label{eq:no-exception}
	\alpha n \eq \itk G\le 2+\sum_{H \in \mathcal{C}(G-X)}\itk H
	\le 2+\alpha(n-|X|)\le\alpha n,
\end{equation}
where the last inequality follows from \(|X|=d+1\ge k+2\).
Thus, \(|X|=k+2\), and every component \(H\) of \(G-X\) is
extremal.

Fix a component $H$ of $G-X$. Let \(xy \in E(G)\) with \(x\in N_G(v)\) and \(y\in V(H)\). Select \(\{v,x\}\) from \(X\), a minimum set attaining \(\eta(H,y)\) from \(H\), and a minimum total \(k\)-clique isolating set from each remaining component. Their union forms a total \(k\)-clique isolating set of \(G\), since \(xy\) provides a selected neighbor for \(y\) and \(v\) dominates \(X\). Consequently,
\[
\iota_t(G,k)\le 2+\eta(H,y)+
\sum_{H'\in\mathcal{C}(G-X)\setminus\{H\}}
\iota_t(H',k).
\]
Since equality holds in \eqref{eq:no-exception}, \(\iota_t(G,k)\eq 2+\sum_{H'\in\mathcal C(G-X)}\iota_t(H',k)\). By comparison, we obtain \(\eta(H,y)\ge \iota_t(H,k)\). Together with \eqref{eq:rooted-bound}, this yields \(\eta(H,y)=\iota_t(H,k)\). Every component of $G-X$ is extremal and has at least one edge to $X$. As $xy$ is arbitrary, the preceding induction observation implies that every component of $G-X$ belongs to $\mathcal{E}_k$, and every edge from $X$ to such a component has its other end in the core of that component.

Now take the sets \(D_H\) of Lemma~\ref{lem:family} in all
components $H$ of \(G-X\). If a vertex \(x\) of \(X\) with a
neighbor outside \(X\) satisfied \(\eta(G[X],x)=1\), then we could
select only \(x\) in \(X\). Its selected neighbor in a component
would ensure totality. All edges leaving \(X\) have their
outside ends in the selected sets \(D_H\), so no surviving clique
could meet both \(X\) and its complement. This would give a
total \(k\)-clique isolating set of size \(\alpha n-1\). Thus, by Lemma~\ref{lem:small}, \(\eta(G[X],x)=2\) at each vertex $x \in X$ incident with an edge leaving \(X\). The lemma also shows that there is a unique such vertex of $X$, and that $G[X]$ is a constituent
with this vertex as its connecting vertex. Together with the cores of the
components of \(G-X\), this vertex forms the connected core of
\(G\). Hence, we determine that \(G\in\Ek\).

\medskip
\textbf{Subcase 1.2.} Some component of \(G-X\) is isomorphic to \(K_k\).
\medskip

Let \(b_1\) and \(b_2\) be the numbers of exceptional components of
orders \(k\) and \(k+1\) in $G-X$, respectively. For each exceptional
component \(L\), choose an edge \(x_Ly_L\) from \(N_G(v)\) to
\(L\), where \(y_L\in V(L)\). Let \(S\) be the set of
distinct vertices \(x_L\), and write \(s=|S| \geq 1\).
Select \(v\), all vertices of \(S\), and \(y_L\) for every
exceptional component \(L\) of order \(k+1\). In all
nonexceptional components of $G-X$, we use minimum total \(k\)-clique isolating sets. The vertex
\(v\) dominates \(X\) and is adjacent to each vertex of \(S\).
For an exceptional component of order \(k\), the vertex
\(x_L\) dominates \(y_L\), which destroys its $k$-clique. For one
of order \(k+1\), the selected vertex \(y_L\) has a neighbor
in \(L\) and hence its closed neighborhood leaves at most
\(k-1\) vertices in \(L\). The set $D$ of selected vertices is therefore total and
\(k\)-clique isolating for the whole graph $G$.

The difference between twice the number of vertices in \(X\)
and the exceptional components and \((k+2)\) times the number
of selected vertices there is
\begin{equation}\label{eq:count}
\begin{aligned}
&2\bigl(d+1+kb_1+(k+1)b_2\bigr)-(k+2)(1+s+b_2)\\
&\hspace{3em}=2(d-s)+k(b_1-1)+k(b_1+b_2-s) \geq 0,
\end{aligned}
\end{equation}
because \(b_1\ge1\),
\(s\le d\) and \(s\le b_1+b_2\). Let \(\mathcal{H}_g\) be the set of nonexceptional
components of \(G-X\). Thus, by \eqref{eq:count} and the observation at the beginning of Section \ref{sec:prelim}, we have
\begin{equation}\label{eq:induction1.2}
\begin{aligned}
	\alpha n=\iota_t(G,k)
	&\le 1+s+b_2+\sum_{H\in\mathcal{H}_g}\iota_t(H,k)\\
	&\le \alpha\bigl(d+1+kb_1+(k+1)b_2\bigr)
	+\alpha\sum_{H\in\mathcal{H}_g}|V(H)|=\alpha n.
\end{aligned}
\end{equation}
Consequently, equality holds throughout, and it follows that every nonexceptional component of $G-X$ is extremal. Moreover, we obtain $b_1=1$ and $s=d=b_1+b_2$. The latter equality implies that all vertices of \(N_G(v)\) are
used exactly once. Note that the choices of the edges \(x_Ly_L\) were arbitrary. Therefore, each exceptional component $L$ has exactly one neighbor $x_L$ in \(X\); if it had another neighbor $x_L'$, then changing its attachment choice to $x_L'$ would give $s=d-1$, a contradiction.

Since $b_1 \eq 1$, there exists a unique exceptional component isomorphic to $K_k$ in $G-X$. For each exceptional component \(L\) of order \(k+1\), the graph \(L-N_G(x_L)\) must contain a \(k\)-clique.
Otherwise, we could omit \(y_L\) from the selected set, thereby obtaining a total $k$-clique isolating set of size
$\alpha n-1$, contradicting the extremality of $G$.
Thus, \(y_L\) is the unique neighbor of \(x_L\) in \(L\),
and \(L-y_L\cong K_k\). It follows that \(G[\{x_L\}\cup V(L)]\)
has the structure of a constituent with connecting vertex \(x_L\).

Let \(Q\) be the unique exceptional component of order \(k\) and let
\(x=x_Q\). We claim that \(x\) has no neighbors outside
\(\{v\}\cup V(Q)\) in $G$. First, it has no neighbor in other exceptional
components by the uniqueness of their attachment edges. Recall that $S \eq N_G(v)$, since $s \eq d$. If \(x\) had
a neighbor in \(S\setminus\{x\}\), then we could omit \(v\) from
the selected set, thereby reducing its size by one. Clearly, \(X\) would
still be dominated, and every selected vertex would still
have a selected neighbor. Finally, if \(x\) had a neighbor \(u\) in a
nonexceptional component \(H\) in $G-X$, then $H$ is extremal, and we could again omit \(v\)
and use a minimum set for \(\eta(H,u)\) in place of the
total $k$-clique isolating set in \(H\). The edge \(xu\) would supply a selected
neighbor to \(x\) and \(u\), and the cost in \(H\) would
not increase by \eqref{eq:rooted-bound}. Both cases
contradict the extremality of $G$. The claim follows. Thus,
\(G[\{v,x\}\cup V(Q)]\) is a constituent with connecting
vertex \(v\) and support vertex \(x\).

It remains to consider the edges between $N_G(v)$ and the nonexceptional components of $G-X$. For every edge \(x_Lu\) from \(N_G(v) \setminus \{x_Q\}\) to such a component \(H\) with $u \in V(H)$, the extremality of $G$, together with
\eqref{eq:rooted-bound}, forces
\(\eta(H,u)=\itk H\). Otherwise, a minimum set for
\(\eta(H,u)\) could replace the total $k$-clique isolating set in \(H\) in the
original construction using \(v\) and all vertices of \(S \eq N_G(v)\). By the characterization of equality in
\eqref{eq:rooted-bound}, we know that all nonexceptional components of $G-X$ belong to \(\Ek\). Since $G$ is connected, every such component has some attachment edges to $N_G(v)\setminus\{x_Q\}$, and every attachment edge meets the corresponding component at a core vertex. The connecting vertices in \(X\) are \(v\) and the vertices of \(N_G(v)\setminus\{x_Q\}\), which induce a connected graph since each one is adjacent to \(v\). Adding the cores of the
nonexceptional components gives the connected core of
\(G\), and we conclude that \(G\in\Ek\).

\medskip
\textbf{Subcase 1.3.} The exceptional components of \(G-X\) all have order \(k+1\), and at least one exists.
\medskip

Use the same selection as in Subcase 1.2, where \(b_1=0\). Similar to \eqref{eq:count}, we have
\begin{equation}\label{eq:count-1}
2\bigl(d+1+(k+1)b_2\bigr)-(k+2)(1+s+b_2)=2(d-s)+k(b_2-s-1).
\end{equation}
If \(b_2>s\), then since $d \geq s$, we get \(2(d-s)+k(b_2-s-1)\ge0\). Equality would require \(s=d\).
In this case, \(v\) can be omitted from the construction of the selected set because \(S=N_G(v)\)
and each selected vertex in \(S\) has a selected neighbor
in an exceptional component of $G-X$. Moreover, the entire set \(X\) would
still be dominated. By the same argument as in \eqref{eq:induction1.2} with $b_1 \eq 0$, we would get a contradiction to the extremality of $G$. This shows that \(s=b_2\) for every choice of the attachment edges $x_Ly_L$.

Write \(L_1,\ldots,L_{b_2}\) for the exceptional components of $G-X$, and
let \(S_i\subseteq N_G(v)\) be the set of vertices with a
neighbor in \(L_i\). The sets \(S_i\) are pairwise disjoint,
since a shared vertex could be chosen twice and would give
\(s<b_2\). Recall that $d \geq s \eq b_2$. Put \(t=d-b_2 \geq 0\). Then the right side of \eqref{eq:count-1} reduces to \(2t-k\). If \(t> \frac{k}{2}\), then $1+s+b_2<\alpha\bigl(d+1+(k+1)b_2\bigr)$. An argument analogous to that in
\eqref{eq:induction1.2} would yield a contradiction.
Hence \(t\le \frac{k}{2}\). For every \(z\in S_i\),
we also show that \(L_i-N_G(z)\) contains a \(k\)-clique. Otherwise, choosing
\(x_{L_i}=z\) would allow us to omit \(y_{L_i}\), thereby saving one selected vertex. With this modified selection, the counting difference in \eqref{eq:count-1} increases by $k+2$, yielding that
\begin{equation*}
\begin{aligned}
	2(d+1+(k+1)b_2) - (k+2)(1+s+b_2) + (k+2) = (2t-k) + k+2 = 2t+2 > 0.
\end{aligned}
\end{equation*}
Similar to \eqref{eq:induction1.2}, we would obtain a contradiction again.
Therefore, each \(z\in S_i\)
has a unique neighbor in \(L_i\), and deleting that neighbor
from \(L_i\) leaves a \(k\)-clique.

\begin{figure}[htbp]
	\centering
	\begin{tikzpicture}[
		x=8.6mm,y=7.7mm,
		scale=1.22,
		vertex/.style={circle,draw,fill=white,inner sep=1.55pt},
		corevertex/.style={vertex,fill=black,inner sep=1.7pt},
		every path/.style={line width=.53pt},
		every label/.style={font=\small,inner sep=2pt},
		boundary/.style={dashed,rounded corners=3pt,
			line width=.45pt}
		]
		
		\draw[boundary] (-.65,-.25) rectangle (3.35,3.95);
		\draw[boundary] (2.05,-.02) rectangle (3.18,3.45);
		\draw[boundary] (4.05,-.25) rectangle (7.75,3.95);
		
		\node[font=\small] at (.70,3.58) {$X=N_G[v]$};
		\node[font=\small] at (2.62,3.08) {$S_i$};
		\node[font=\small] at (5.90,3.58) {$L_i$};
		
		\node[vertex,label=left:$v$] (v) at (0,1.50) {};
		\node[vertex] (u1) at (.85,2.85) {};
		\node[vertex] (u2) at (1.10,2.35) {};
		
		\node[corevertex,label=below:$x_i$] (xi) at (2.62,2.60) {};
		\node[vertex] (s1) at (2.62,1.50) {};
		\node[vertex] (s2) at (2.62,.40) {};
		
		\foreach \z in {u1,u2,xi,s1,s2}{
			\draw (v)--(\z);
		}
		
		\draw (u1)--(u2)--(xi)--(u1);
		
		\node[corevertex,label={above:$y_i=y$}] (y) at (4.55,2.60) {};
		\node[vertex,label=below:$y'$] (yp) at (4.55,.40) {};
		\node[vertex] (a) at (6.40,2.90) {};
		\node[vertex] (b) at (7.25,1.50) {};
		\node[vertex] (c) at (6.40,.10) {};
		
		\draw (a)--(b)--(c)--(a);
		\foreach \z in {a,b,c}{
			\draw (y)--(\z);
			\draw (yp)--(\z);
		}
		
		\draw (s1)--(y);
		\draw (s2)--(yp);
		
		\draw[line width=1pt] (xi)--(y);
		
	\end{tikzpicture}
	\caption{An illustration of the choice of the attachment
		edge \(x_i y_i\) for \(k=4\), where
		\(L_i\cong K_5-yy'\) and \(y_i=y\).
		The filled vertices are selected.}
	\label{fig:attachment}
\end{figure}
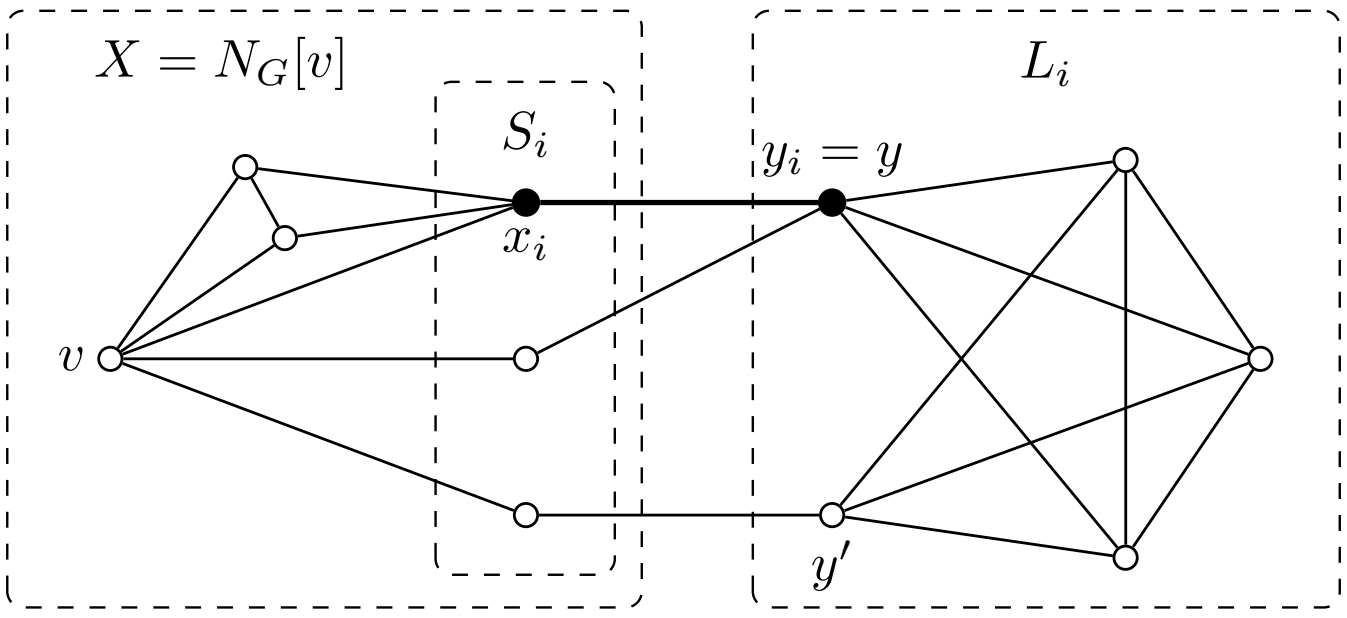

We claim that \textit{for every \(i\), an attachment edge \(x_i y_i\) with \(x_i\in S_i\)
can be chosen so that no \(k\)-clique meeting both \(L_i\) and its complement survives deletion of \(N_G[\{x_i,y_i\}]\).} Indeed, if \(L_i\) is complete, then any chosen \(y_i\) dominates \(L_i\).
If all vertices of \(S_i\) have the same neighbor in \(L_i\),
then select that neighbor as $y_i$, so every edge leaving \(L_i\) has a
selected end in \(L_i\). In the remaining case, there are
two distinct vertices \(y,y'\) of \(L_i\) whose deletion
leaves a \(k\)-clique, and \(L_i\) is not complete. As shown in Figure \ref{fig:attachment}, the only
possible nonedge in \(L_i\) is \(yy'\), and \(y,y'\) are the only possible neighbors of
\(S_i\) in \(L_i\). Since $S_i \subseteq N_G(v)$ and the sets $S_i$ are pairwise disjoint, by $k \geq 3$ and $t \leq \frac{k}{2}$, we have
\[
|S_i|\le d-(b_2-1)=t+1\le \frac{k}{2}+1<2(k-1).
\]
One of $y$ and $y'$, say \(y'\), therefore has at most \(k-2\)
neighbors in \(S_i\). Choose \(y_i=y\) and an adjacent
\(x_i\in S_i\). The only vertex of \(L_i\) outside
\(N_G[y_i]\) is \(y'\), and \(y'\) has at most \(k-2\)
neighbors outside \(L_i\). Thus, after deleting \(N_G[\{x_i,y_i\}]\), at most \(k-2\) edges
leaving \(L_i\) remain, and hence no surviving \(k\)-clique
can meet both \(L_i\) and its complement. This proves the claim.

Fix these choices, put \(S=\{x_1,x_2,\ldots,x_{b_2}\}\), and let
\[
H=G-\Bigl(S\cup\bigcup_{i=1}^{b_2}V(L_i)\Bigr).
\]
Write \(H_v\) for the component of \(H\) containing \(v\).
It contains all vertices of \(Z=N_G(v)\setminus S\). Each other
component of \(H\) is a nonexceptional component of \(G-X\).
Selecting all pairs \(\{x_i,y_i\}\) destroys every \(k\)-clique
contained in some \(L_i\) and, by the preceding claim, every
\(k\)-clique meeting both \(L_i\) and its complement.
Moreover, since every vertex of \(S\) is selected, every \(k\)-clique containing a vertex of \(S\)
is also destroyed. It follows that every surviving \(k\)-clique is contained in \(H\).

Suppose that \(H_v\) is exceptional. Select \(v\) in addition to all pairs \(\{x_i,y_i\}\). It is clear that \(v\) dominates \(\{v\}\cup Z\) and has a selected neighbor in \(S\). Since \(H_v\) is connected and
\(k\leq |V(H_v)|\leq k+1\), we have \(|N_{H_v}[v]|\geq 2\). Thus, \(H_v-N_{H_v}[v]\) has at most \(k-1\) vertices and hence is \Kfree. By additionally taking minimum total \(k\)-clique isolating sets in the other components of \(H\), we obtain a total \(k\)-clique isolating set of \(G\) of size at most
\[
2b_2+1+\alpha\bigl(\order H-\order {H_v}\bigr)
<2b_2+\alpha\order H=\alpha n,
\]
since $|V(H)| \eq n - (k+2)b_2$ and \(\alpha\order {H_v}\ge \alpha k>1\). This is impossible.
Therefore, we may assume that all components of \(H\) are nonexceptional.

Together with the observation at the beginning of Section \ref{sec:prelim}, selecting the pairs \(\{x_i,y_i\}\) and minimum total \(k\)-clique isolating sets in the components of \(H\) now gives
\begin{equation}\label{eq:extremity}
	\alpha n\le 2b_2+\sum_{H' \in \mathcal{C}(H)}\iota_t(H',k)\le 2b_2+\alpha\order H=\alpha n.
\end{equation}
Thus, all components of \(H\) are extremal. Each of them has a
neighbor in \(S\): the component \(H_v\) contains \(v\) and $S \subseteq N_G(v)$;
every other component has no neighbor in any \(L_i\),
so connectedness gives an edge to \(S\). For every edge
\(x_iu\) with \(u\) in a component \(H'\) of \(H\), the selection of the pair $\{x_i,y_i\}$ permits a minimum set for \(\eta(H',u)\) to replace the minimum total \(k\)-clique isolating set in \(H'\). The vertex
\(x_i\) supplies a selected neighbor to \(u\), and the
pairs still destroy all $k$-cliques meeting both $L_j$ and its complement for any $j$. Consequently, 
\[
\iota_t(G,k)\leq 2b_2+\eta(H',u)+\sum_{\substack{R\in\mathcal{C}(H) \setminus \{H'\}}}\iota_t(R,k).
\]
By \eqref{eq:extremity}, we have \(\eta(H',u) \geq \iota_t(H',k)\). Combining with \eqref{eq:rooted-bound}, we can determine that \(\eta(H',u)=\iota_t(H',k)\). Every component of \(H\) therefore belongs to \(\Ek\), and all
edges from \(S\) to $H$ end in their cores. In particular, \(v\)
is in the core of \(H_v\).

Use the sets \(D_{H'}\) of Lemma~\ref{lem:family} in the
components $H'$ of \(H\), together with all pairs \(\{x_i,y_i\}\).
All vertices of $Z$ are now selected, since each is
a neighbor of the core vertex $v$ in $H_v$ and hence
is either a vertex of the core $F_v$ or the support
vertex $s_v$ of $v$. Equivalently, we have $Z \eq N_{H_v}(v)$ and $Z=N_{F_v}(v)\cup\{s_v\}$. Recall that $S_i = \{x \in N_G(v) : N_G(x) \cap V(L_i) \neq \emptyset\}$. Suppose some \(x_i'\in S_i\setminus\{x_i\}\) has a neighbor \(y'\) in
\(L_i\). Since $x_i' \in N_G(v) \setminus S \eq Z$, the vertices \(x_i'\) and $v$ are selected. If \(y'=y_i\), then omit \(x_i\). The vertex \(y_i\) has a selected neighbor
\(x_i'\), and \(x_i\) is dominated by \(v\). If \(y'\ne y_i\), then omit \(y_i\). The vertex \(x_i\) has a selected neighbor
\(v\), and at least two vertices of \(L_i\) are dominated
by \(x_i\) and \(x_i'\). In both instances, all vertices of \(X\)
remain dominated, every $k$-clique inside any \(L_j\) is
destroyed, and the selections in \(H\) are unchanged.
This gives a total $k$-clique isolating set of $G$ of size \(\alpha n-1\), a
contradiction. Hence, we determine that \(S_i=\{x_i\}\) for each \(i\).

Recall that $N_G(x_i) \cap V(L_i) = \{y_i\}$ and $L_i - y_i \cong K_k$. We conclude that each \(G[\{x_i\}\cup V(L_i)]\) is a
constituent with connecting vertex \(x_i\). The cores of
the components of \(H\) and the vertices of \(S\) induce a
connected graph, since \(v\) is a core vertex adjacent to
every vertex of \(S\) and each element of $\mathcal{C}(H) \setminus \{H_v\}$ has an edge to
\(S\) through its core. Thus, \(G\in\Ek\).

\medskip
\noindent\textbf{Case 2. Every vertex in a \(k\)-clique of $G$ has degree at most \(k\).}
\medskip

We first describe how the \(k\)-cliques can intersect in $G$. Suppose two
distinct \(k\)-cliques have a common vertex. Every common vertex
is adjacent to every other vertex of their union. Clearly, the union has order at least $k+1$, while the degree 
hypothesis implies that it has order at most $k+1$. 
Hence, their union has order exactly $k+1$, and the 
two $k$-cliques share exactly $k-1$ vertices. If the two vertices outside the intersection
were adjacent, then the union would be a $(k+1)$-clique and all its vertices
would have degree \(k\). This is impossible, since \(G\) is connected
and \(n>k+2\). Thus, the union of any two distinct intersecting $k$-cliques in $G$
induces a copy of $K_{k+1}$ with one edge deleted.

Let $Q_1$ and $Q_2$ be two distinct intersecting $k$-cliques in $G$, and let $U=V(Q_1)\cup V(Q_2)$. Under the present assumptions, every $k$-clique meeting $U$ is entirely contained in $U$. Indeed, a $k$-clique containing one of the common vertices is wholly inside the union, since each common vertex of $Q_1$ and $Q_2$ already has \(k\) neighbors
in $U$. The two remaining vertices of $U$ are nonadjacent, and each has at most one neighbor outside $U$.
Since $k\geq 3$, any $k$-clique containing either of these two vertices must also contain a common vertex of $Q_1$ and $Q_2$, and hence is contained in $U$. This proves that all
\(k\)-cliques of $G$ are contained in pairwise disjoint vertex sets, each inducing
\(K_k\) or \(K_{k+1}\) with one edge deleted. We call the induced
subgraphs \emph{clique blocks}. In a \(k\)-clique block,
each vertex has at most one neighbor outside the block. In
the other type of block, only the two ends of the missing edge
can have outside neighbors, and each has at most one.
Every vertex of a block, when selected, destroys all \(k\)-cliques
inside that block.

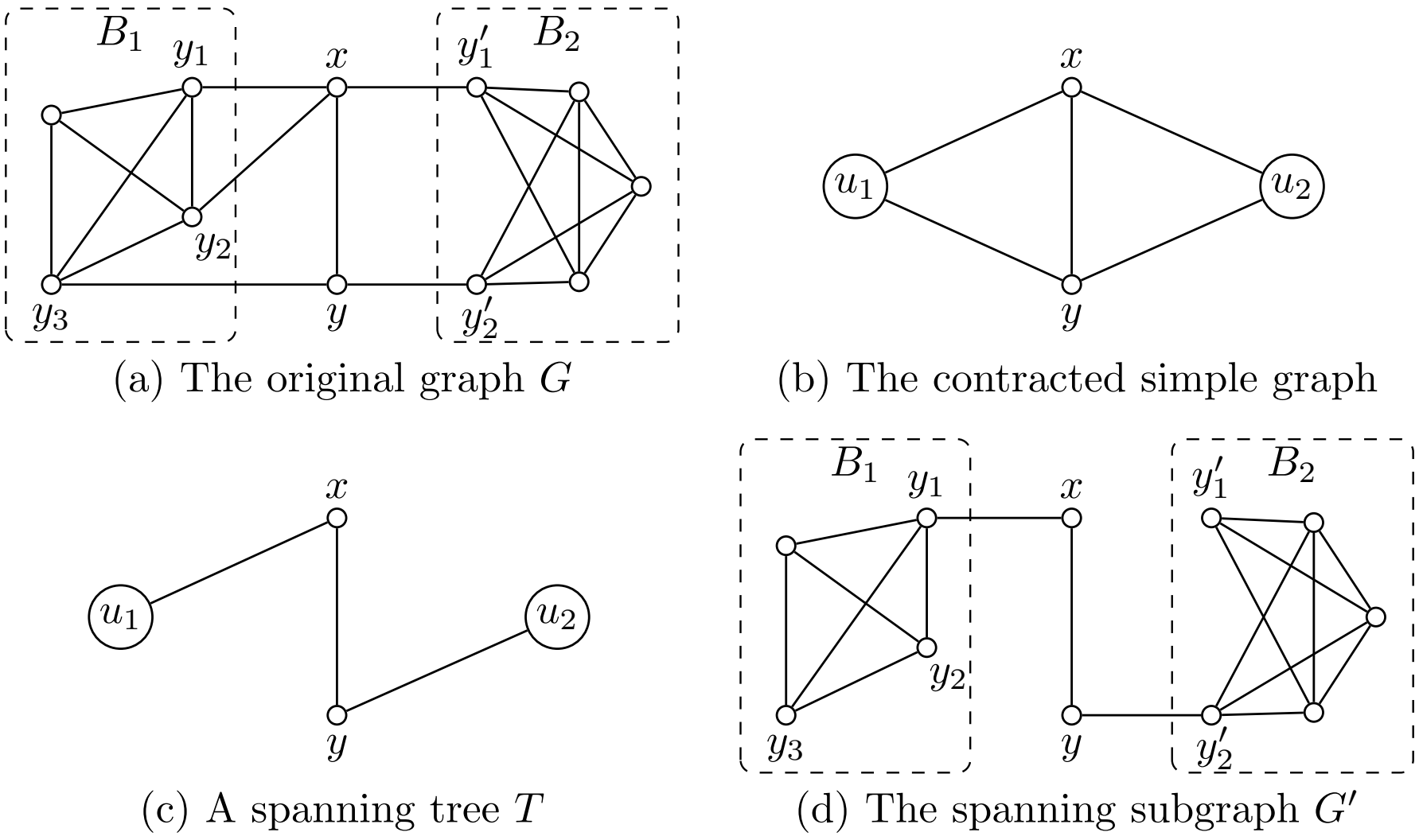
\begin{figure}[htbp]
	\centering
	\begin{tikzpicture}[
		x=8.6mm,y=7.7mm,
		scale=1.00,
		vertex/.style={circle,draw,fill=white,inner sep=1.55pt},
		blocknode/.style={circle,draw,fill=white,
			minimum size=15pt,inner sep=1pt,font=\small},
		every path/.style={line width=.53pt},
		every label/.style={font=\small,inner sep=2pt},
		boundary/.style={dashed,rounded corners=3pt,
			line width=.45pt},
		panel/.style={font=\small,align=center}
		]
		
		\newcommand{\drawcliquegraph}[1]{%
			\draw[boundary] (-.12,.20) rectangle (2.10,3.80);
			\draw[boundary] (4.05,.20) rectangle (6.38,3.80);
			\node[font=\small] at (.99,3.53) {$B_1$};
			\node[font=\small] at (5.21,3.53) {$B_2$};
			
			\node[vertex,label=above:$y_1$] (a) at (1.68,2.95) {};
			\node[vertex,label={[xshift=-3.5pt]below right:$y_2$}] (b) at (1.68,1.55) {};
			\node[vertex,label=below:$y_3$] (c) at (.32,.82) {};
			\node[vertex] (d) at (.32,2.65) {};
			\draw (a)--(b)--(c)--(d)--(a);
			\draw (a)--(c) (b)--(d);
			
			\node[vertex,label=above:$y_1'$] (p) at (4.43,2.95) {};
			\node[vertex,label={[yshift=2pt,xshift=1pt]below:$y_2'$}] (q) at (4.43,.82) {};
			\node[vertex] (r) at (5.42,2.90) {};
			\node[vertex] (s) at (6.02,1.88) {};
			\node[vertex] (t) at (5.42,.85) {};
			\draw (r)--(s)--(t)--(r);
			\foreach \z in {r,s,t}{
				\draw (p)--(\z) (q)--(\z);
			}
			
			\node[vertex,label=above:$x$] (x) at (3.08,2.95) {};
			\node[vertex,label=below:$y$] (y) at (3.08,.82) {};
			
			\draw (a)--(x)--(y)--(q);
			
			\ifnum#1=1\relax
			\draw (b)--(x) (x)--(p) (c)--(y);
			\fi
		}
		
		\newcommand{\drawcontractedgraph}[1]{%
			\node[blocknode] (B1) at (.99,1.88) {$u_1$};
			\node[blocknode] (B2) at (5.21,1.88) {$u_2$};
			\node[vertex,label=above:$x$] (x) at (3.08,2.95) {};
			\node[vertex,label=below:$y$] (y) at (3.08,.82) {};
			\draw (B1)--(x)--(y)--(B2);
			\ifnum#1=1\relax
			\draw (x)--(B2) (B1)--(y);
			\fi
		}
		
		\begin{scope}[name prefix=G-]
			\drawcliquegraph{1}
			\node[panel] at (3.13,-.22) {(a) The original graph $G$};
		\end{scope}
		
		\begin{scope}[shift={(7.10,0)},name prefix=H-]
			\drawcontractedgraph{1}
			\node[panel] at (3.13,-.22) {(b) The contracted simple graph};
		\end{scope}
		
		\begin{scope}[shift={(0,-4.65)},name prefix=T-]
			\drawcontractedgraph{0}
			\node[panel] at (3.13,-.22) {(c) A spanning tree $T$};
		\end{scope}
		
		\begin{scope}[shift={(7.10,-4.65)},name prefix=Gp-]
			\drawcliquegraph{0}
			\node[panel] at (3.13,-.22) {(d) The spanning subgraph $G'$};
		\end{scope}
		
	\end{tikzpicture}
	\caption{An illustration of the construction of $G'$ for $k=4$.
		The clique blocks $B_1\cong K_4$ and $B_2\cong K_5-y_1'y_2'$
		are contracted to the block nodes $u_1$ and $u_2$, respectively,
		while $x$ and $y$ are singleton nodes. The parallel edges
		arising from $xy_1$ and $xy_2$ are merged in (b).
		The tree $T$ is obtained by deleting $u_1y$ and $u_2x$,
		and $G'$ by deleting $xy_2$, $yy_3$, and $xy_1'$ from $G$.
		The example illustrates the construction without assuming extremality.}
	\label{fig:contraction}
\end{figure}

There are at least two clique blocks in $G$. Since $G$ contains a $k$-clique, it has at least one clique block. If there were only one, then the two ends of any edge in that block would form a total $k$-clique isolating set of $G$. Since $n>k+2$, we would have $\iota_t(G,k)\leq 2<\alpha n$, contradicting the extremality of $G$. Contract the clique blocks of $G$ to nodes and keep
each vertex outside the blocks as a singleton node. Delete any resulting loops and replace each set of parallel edges by a single edge. To distinguish the vertices of the resulting graph from those of $G$, we refer to the former as nodes. A node representing a clique block is called a \textit{block node}, while a node representing a single vertex outside the blocks is called a \textit{singleton node}. It is easy to see that the resulting graph is connected and simple. Let $T$ be a spanning tree of this graph, and let $G'$ be the connected spanning subgraph of $G$ obtained by retaining all edges within each clique block and exactly one original edge corresponding to each edge of $T$. See Figure~\ref{fig:contraction} for an illustration of this construction. Since $G'$ and $G$ have the same $k$-cliques, every total $k$-clique isolating set of $G'$ is also one of $G$. Clearly, $|V(G')| \eq n > k+2$. By the extremality of $G$ and Theorem~\ref{thm:bound}, we have
\[
\alpha n=\itk G\leq \iota_t(G',k)\leq \alpha n.
\]
Consequently, $\iota_t(G',k)=\alpha n$, and hence $G'$ is also extremal.

Every leaf of $T$ is a block node. Suppose, to the contrary, that $u$ is a singleton leaf of $T$, and let $v$ be the vertex of $G'$ represented by $u$. By the construction of $G'$, we have $d_{G'}(v)=1$. Moreover, $v$ belongs to no $k$-clique. Thus, $G'-v$ is connected and contains all the $k$-cliques of $G'$. Every total $k$-clique isolating set of $G'-v$ is also a total $k$-clique isolating set of $G'$. Since $n-1\geq k+2$, Theorem~\ref{thm:bound} yields
\[
\alpha n=\iota_t(G',k)
\leq \iota_t(G'-v,k)
\leq \alpha(n-1)<\alpha n,
\]
contradicting the extremality of $G'$.

Root $T$ at a block node $r$, and assign to each node a
weight equal to the number of vertices of $G'$ it represents.
For each node $v$ of $T$, let $T_v$ denote the subtree
rooted at $v$. Choose a node $u$ at maximum distance from
$r$ among those for which $T_u$ has total weight at least
$k+2$, and let $W$ be the set of vertices of $G'$
represented by the nodes of $T_u$. By the choice of $u$, every child subtree of $u$ has
total weight at most $k+1$. Moreover, since every leaf
of $T$ is a block node, each such child subtree contains at
least one block node. As every block node has weight
at least $k$, each child subtree of $u$ contains exactly one
block node and at most one singleton node. Consequently,
each child subtree of $u$ represents a branch of one of the
following forms:
\begin{enumerate}[label=(\Alph*), leftmargin=3.6em]
	\setlength{\itemsep}{0pt}
	\item a block inducing $K_{k}$;
	\item a block inducing $K_{k+1}$ with one edge deleted;
	\item a $k$-clique block attached to $u$ in $T$ through
	a singleton node.
\end{enumerate}
In (C), the singleton node must be adjacent to $u$,
since otherwise it would be a leaf of $T$.

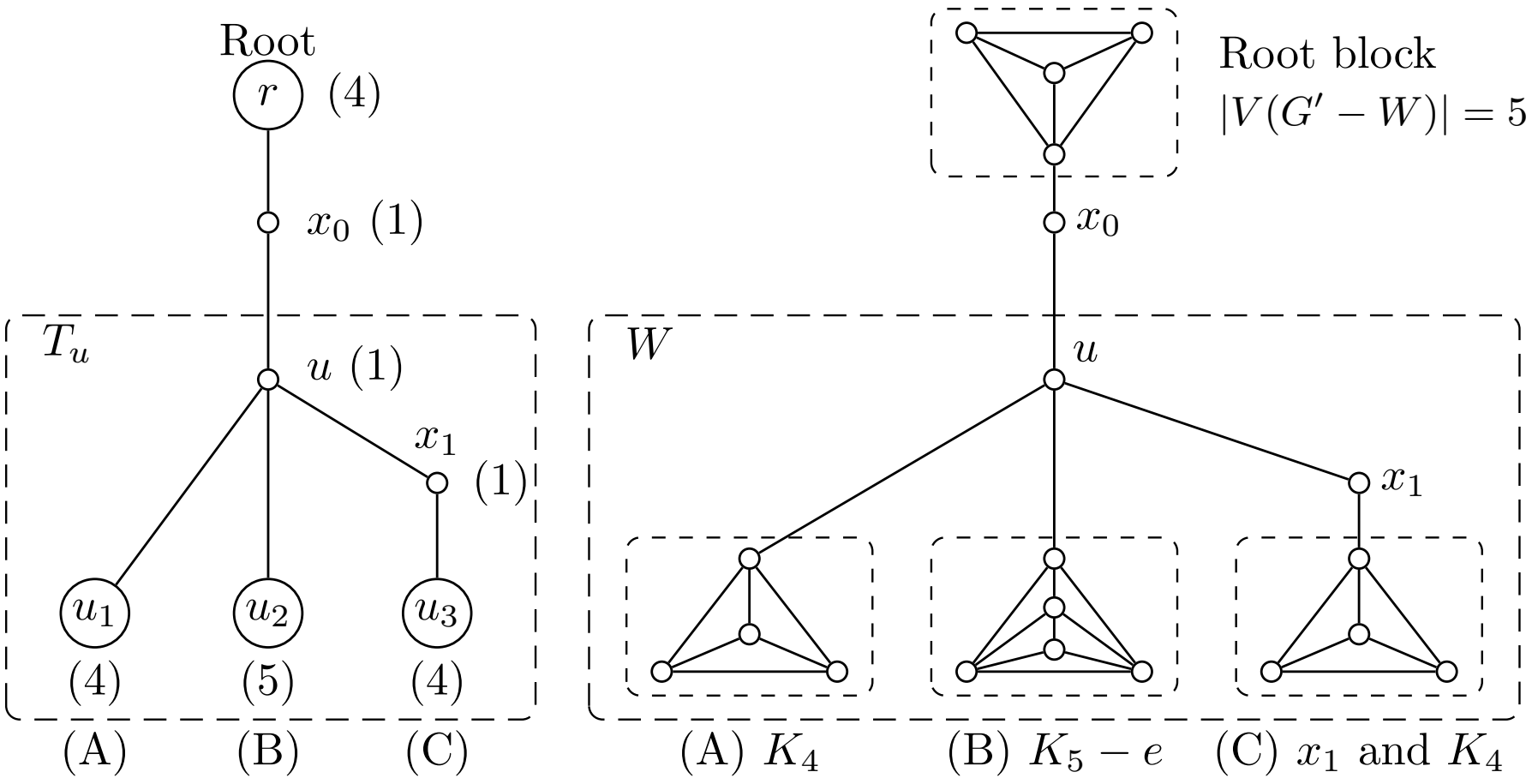
\begin{figure}[htbp]
	\centering
	\begin{tikzpicture}[
		x=8.6mm,y=7.7mm,
		scale=.96,
		vertex/.style={circle,draw,fill=white,inner sep=1.55pt},
		blocknode/.style={circle,draw,fill=white,
			minimum size=15pt,inner sep=1pt,font=\small},
		every path/.style={line width=.53pt},
		every label/.style={font=\small,inner sep=2pt},
		boundary/.style={dashed,rounded corners=3pt,
			line width=.45pt},
		subtree/.style={dash pattern=on 5pt off 3pt,
			rounded corners=3pt,line width=.45pt},
		panel/.style={font=\small,align=center}
		]
		
		\begin{scope}[name prefix=T-]
			
			\draw[subtree] (-.35,.23) rectangle (4.60,4.45);
			\node[font=\small,anchor=west]
			at (-.18,4.16) {$T_u$};
			
			\node[blocknode] (r) at (2.10,6.75) {$r$};
			\node[vertex] (x0) at (2.10,5.42) {};
			\node[vertex] (u) at (2.10,3.78) {};
			\node[blocknode] (b1) at (.48,1.34) {$u_1$};
			\node[blocknode] (b2) at (2.10,1.34) {$u_2$};
			\node[vertex] (x1) at (3.68,2.70) {};
			\node[blocknode] (b3) at (3.68,1.34) {$u_3$};
			
			\draw (r)--(x0)--(u);
			\draw (u)--(b1) (u)--(b2) (u)--(x1)--(b3);
			
			\node[font=\small,anchor=west]
			at (2.47,6.75) {$(4)$};
			\node[font=\small,anchor=west]
			at (2.29,5.42) {$x_0\ (1)$};
			\node[font=\small,anchor=west]
			at (2.29,3.90) {$u\ (1)$};
			\node[font=\small,anchor=west]
			at (3.84,2.70) {$(1)$};
			\node[font=\small,anchor=south]
			at (3.68,2.81) {$x_1$};
			
			\foreach \xx/\ww in {.48/4,2.10/5,3.68/4}{
				\node[font=\small] at (\xx,.61) {$(\ww)$};
			}
			
			\node[font=\small] at (2.10,7.33) {Root};
			\node[panel] at (.48,-.12) {(A)};
			\node[panel] at (2.10,-.12) {(B)};
			\node[panel] at (3.68,-.12) {(C)};
			
			\node[panel] at (2.10,-1.00)
			{(a) The weighted tree $T$};
			
		\end{scope}
		
		\begin{scope}[name prefix=G-]
			
			\draw[subtree] (5.10,.23) rectangle (13.80,4.45);
			\node[font=\small,anchor=west]
			at (5.27,4.16) {$W$};
			
			\draw[boundary] (5.45,.48) rectangle (7.75,2.13);
			\draw[boundary] (8.30,.48) rectangle (10.60,2.13);
			\draw[boundary] (11.15,.48) rectangle (13.45,2.13);
			\draw[boundary] (8.30,5.90) rectangle (10.60,7.65);
			
			\node[vertex,label=above right:$u$]
			(u) at (9.45,3.78) {};
			\node[vertex,label=right:$x_0$]
			(x0) at (9.45,5.42) {};
			\node[vertex,label=right:$x_1$]
			(x1) at (12.30,2.70) {};
			
			\node[vertex] (a1) at (6.60,1.91) {};
			\node[vertex] (a2) at (5.78,.73) {};
			\node[vertex] (a3) at (7.42,.73) {};
			\node[vertex] (a4) at (6.60,1.12) {};
			
			\draw (a1)--(a2)--(a3)--(a1);
			\foreach \z in {a1,a2,a3}{
				\draw (a4)--(\z);
			}
			
			\node[vertex] (b1) at (9.45,1.91) {};
			\node[vertex] (b2) at (8.63,.73) {};
			\node[vertex] (b3) at (10.27,.73) {};
			\node[vertex] (b4) at (9.45,1.40) {};
			\node[vertex] (b5) at (9.45,.96) {};
			
			\draw (b2)--(b3)--(b4)--(b2);
			\foreach \z in {b2,b3,b4}{
				\draw (b1)--(\z) (b5)--(\z);
			}
			
			\node[vertex] (c1) at (12.30,1.91) {};
			\node[vertex] (c2) at (11.48,.73) {};
			\node[vertex] (c3) at (13.12,.73) {};
			\node[vertex] (c4) at (12.30,1.12) {};
			
			\draw (c1)--(c2)--(c3)--(c1);
			\foreach \z in {c1,c2,c3}{
				\draw (c4)--(\z);
			}
			
			\node[vertex] (r1) at (9.45,6.13) {};
			\node[vertex] (r2) at (8.63,7.40) {};
			\node[vertex] (r3) at (10.27,7.40) {};
			\node[vertex] (r4) at (9.45,6.98) {};
			
			\draw (r1)--(r2)--(r3)--(r1);
			\foreach \z in {r1,r2,r3}{
				\draw (r4)--(\z);
			}
			
			\draw (r1)--(x0)--(u);
			\draw (u)--(a1) (u)--(b1) (u)--(x1)--(c1);
			
			\node[panel] at (6.60,-.12) {(A) $K_4$};
			\node[panel] at (9.45,-.12) {(B) $K_5-e$};
			\node[panel] at (12.30,-.12) {(C) $x_1$ and $K_4$};
			
			\node[font=\small,anchor=west]
			at (10.82,7.20) {Root block};
			\node[font=\footnotesize,anchor=west]
			at (10.82,6.55) {$|V(G'-W)|=5$};
			
			\node[panel] at (9.45,-1.00)
			{(b) The corresponding graph $G'$};
			
		\end{scope}
		
	\end{tikzpicture}
	\caption{An illustration of the three branch types and the
		enlargement of $W$ for $k=4$. The numbers in parentheses
		in (a) are node weights. Initially, $|W|=15$, as obtained by summing the node
		weights in $T_u$.
		Since $|V(G'-W)|=5<k+2$, $W$ is
		enlarged to $V(G')$, and that part becomes an additional
		branch of type (C) at $u$. The graph $G'$ in this example is not assumed to be extremal.}
	\label{fig:rooted-branches}
\end{figure}

If $G'-W$ is nonempty, then it is connected and contains the clique block represented by $r$. If it has order at most \(k+1\), then enlarge $W$ to $V(G')$ and treat the part formerly outside \(W\) as one more branch at \(u\).
Since the corresponding subtree contains the block
node $r$ and has total weight at most $k+1$, the same
argument shows that this additional branch is also of
type (A), (B), or (C).
See Figure~\ref{fig:rooted-branches} for an illustration
of the three branch types and the enlargement of $W$.
Thus, after this possible enlargement, $G'-W$ is either
empty or a connected graph of order at least $k+2$.

Among the branches in $G'[W]$, let \(b_1\) be the number of branches of type (A) in \(W\) and
let $b_2$ the total number of branches of types (B) and (C).
For each such branch, let $xy$ be its attachment edge,
where $x$ is a vertex represented by $u$ and $y$ lies
in the branch. For a branch of type (A), selecting $x$
suffices to destroy the unique $k$-clique in the branch.
For a branch of type (B) or (C), selecting $y$ destroys
all $k$-cliques in the branch, and selecting both $x$
and $y$ ensures that each has a selected neighbor.
Since $T$ is a tree, every edge of $G'$ corresponding
to an edge of $T$ is a bridge. As $k\geq 3$, no
$k$-clique contains such an edge in $G'$. In particular, no
$k$-clique meets both $W$ and $V(G')\setminus W$.

In each of the following cases, we construct a total \(k\)-clique isolating set \(D_W\)
in \(G'[W]\) and compare its size with \(\alpha|W|\).
If $R \eq G'-W$ is nonempty, then let
$D_R$ be a minimum total $k$-clique isolating set of
$G'-W$. Otherwise, we set $D_R=\emptyset$. By the choice of $W$ and Theorem~\ref{thm:bound},
we have
\[
|D_R|\leq \alpha(n-|W|).
\]
Since both sets induce subgraphs without isolated
vertices and no $k$-clique of $G'$ meets both $W$ and
its complement, $D_W\cup D_R$ is a total $k$-clique
isolating set of $G'$. Consequently,
\begin{equation}\label{eq:count-W}
	\alpha n
	=\iota_t(G',k)
	\leq |D_W|+|D_R|
	\leq |D_W|+\alpha(n-|W|),
\end{equation}
which yields that $|D_W|\geq\alpha|W|$. Moreover, if $|D_W|=\alpha|W|$ and $G'-W$ is nonempty,
then equality holds throughout the above inequalities,
and hence $G'-W$ is extremal.

\medskip
\textbf{Subcase 2.1.} The node \(u\) is a singleton.
\medskip

If \(b_2\ge1\), then select the vertex of \(u\) and the branch ends
of the attachment edges in the \(b_2\) branches of types (B)
and (C). The selected vertex at \(u\) has a selected
neighbor in a branch, and it destroys every $k$-clique in the
branches of type (A). Then
\[
2|W|-(k+2)|D_W|
=2\bigl(1+kb_1+(k+1)b_2\bigr)-(k+2)(1+b_2)
=k(2b_1+b_2-1)\ge0.
\]
If \(b_2=0\), then \(b_1\ge2\) since \(|W|\ge k+2\). Select the
vertex of \(u\) and the branch end of any one attachment
edge in the \(b_1\) branches of type (A). This pair total $k$-clique isolates all the branches, and
\(2(1+kb_1)-2(k+2)>0\), a contradiction to $|D_W|\geq\alpha|W|$.

Equality therefore requires \(b_1=0\) and \(b_2=1\).
If the unique branch is of type (C), then $G'[W]$ is a constituent
whose connecting and support vertices are represented by $u$ and
the singleton node in the branch, respectively. If the branch is
of type (B), then the degree hypothesis forces the attachment edge to
meet the block at an end of its missing edge. Deleting this
end leaves a copy of $K_k$, so $G'[W]$ is
a constituent whose connecting vertex is represented by $u$
and whose support vertex is this end.
In either case, \(|W|=k+2\). Since \(n>k+2\), the graph
\(G'-W\) is nonempty, and equality in \eqref{eq:count-W} makes it
extremal. For clarity, let $x$ be the vertex represented by $u$, and let \(z\) be the end in \(G'-W\) of the edge
leaving \(W\). Since $x$ is selected, it can supply a selected neighbor
to $z$ in a minimum set attaining $\eta(G'-W,z)$.
Consequently, by (1) and the extremality of $G'-W$,
\[
	\alpha n
	=\itk{G'}
	\le 2+\eta(G'-W,z)
	\le 2+\itk{G'-W}
	=2+\alpha(n-k-2)
	=\alpha n.
\]
Thus, equality holds throughout, and in particular,
$\eta(G'-W,z)=\itk{G'-W}$.
By the preceding induction observation, $G'-W$ belongs
to $\Ek$ with $z$ in its core. Adjoining the constituent
$G'[W]$ to this core via the edge $xz$ gives $G'\in\Ek$.

\medskip
\textbf{Subcase 2.2.} The node \(u\) represents a $k$-clique block.
\medskip

By the degree hypothesis in Case 2, the ends of the branch edges in the $k$-clique block are all
distinct. Moreover, we have $b_1 +b_2\leq k$. If there is only one branch, then select both ends
of its edge to the block. This pair total $k$-clique isolates the block and
the branch in $G'[W]$, and \(|W|\ge2k>k+2\). We obtain a contradiction to $|D_W|\geq\alpha|W|$. Hence, at least two branches
are needed for equality. In that event, select all ends
of the branch edges in the block and also the branch ends
in the \(b_2\) branches of types (B) and (C). The selected
block vertices are adjacent to one another, so
\(D_W\) is total, $k$-clique isolating, and has size \(b_1+2b_2\). By calculation, we have
\[
2|W|-(k+2)|D_W|=2(k + kb_1 + (k + 1)b_2) - (k + 2)(b_1 + 2b_2) \eq 2k+(k-2)b_1-2b_2\ge0
\]
since \(b_2\le k\). Equality forces \(b_1=0\) and \(b_2=k\).
All block vertices are then incident with a branch edge,
so there is no edge from $u$ to a parent node outside \(W\). Hence,
\(W=V(G')\). Each block vertex, together with its own branch,
forms a constituent, as in Subcase 2.1. Thus, we determine that \(G'\in\Ek\) with
the \(k\)-clique block as its core.

\medskip
\textbf{Subcase 2.3.} The node \(u\) represents a block inducing \(K_{k+1}\) with one edge deleted.
\medskip

There is at least one branch since \(|W|\ge k+2\), and
there are at most two branches since the two ends of the
missing edge are the only possible ends of branch edges
in the block. Selecting both ends of all branch edges
gives a total $k$-clique isolating set of $G'[W]$ of size \(2(b_1+b_2)\). In this case, since $k \geq 3$ and $1 \leq b_1+b_2 \leq 2$, we have
\[
2|W|-(k+2)|D_W|=2(kb_1 + (k + 1)(b_2+1)) - 2(k + 2)(b_1 + b_2) \eq 2(k+1)-4b_1-2b_2\ge0.
\]
Equality is possible in this count only if \(k=3\),
\(b_1=2\) and \(b_2=0\). But in that case the two block ends of
the branch edges and one of their common neighbors in the block form
a total $k$-clique isolating set $D_W^*$ of size three: the two block ends destroy the two branch $k$-cliques and also destroy all $k$-cliques of the block. We have $2|W| - (k + 2)|D_W^*| = 2 \times 10 - 5 \times 3= 5 > 0$, so this case gives a strict inequality, a contradiction.

\medskip
In all possible equality cases, we have shown that
$G'\in\Ek$. Let $q$ be the order of the core of $G'$. Since
$n=(k+2)q>k+2$, we have $q\ge2$. Moreover, $G'$ is a
spanning subgraph of $G$ with the same $k$-cliques as $G$,
and $\itk{G}=\alpha n=2q$. Therefore, Lemma~2.3 gives $G\in\Ek$.
This completes the proof of Theorem~\ref{thm:main}.

\section{Future work}

Beyond the characterization of extremal graphs established in Theorem~\ref{thm:main}, we can
further establish the uniqueness of their structural
decomposition for $n>k+2$. The auxiliary parameter
$\eta(G,x)$, originally introduced to facilitate the
inductive proof of our main result, may also be of
independent interest. In particular, it provides a precise characterization of the core of an extremal graph, which yields the following corollary.

\begin{corollary}\label{cor:core}
	Let \(G\) be a connected graph of order \(n > k + 2\) satisfying \(\iota_t(G, k) = \frac{2n}{k+2}\).
	Then its core and constituents are uniquely determined. Moreover, the core
	consists of the vertices \(x\) satisfying \(\eta(G,x)=\itk G\).
\end{corollary}

\begin{proof}
	By Theorem~\ref{thm:main}, we have
	$G\in\mathcal{E}_k$.
	Let $F$ be the core in any construction of $G$
	as a member of $\mathcal{E}_k$.
	By Lemma~\ref{lem:family}, a vertex $x$ belongs
	to $V(F)$ if and only if $\eta(G,x)=\itk G$.
	Since this condition depends only on $G$,
	the core $F$ is uniquely determined.
	
	By the definition of $\mathcal{E}_k$, each
	component $H$ of $G-V(F)$ is joined to $F$
	by exactly one edge. If $y$ is the end of
	this edge in $F$, then
	$G[V(H)\cup\{y\}]$ is the constituent at $y$.
	Hence, the constituents are also uniquely
	determined. This establishes the desired result.
\end{proof}

Every graph in the infinite family of extremal graphs constructed
in \cite{CCC} for \(k=2\) has a cut edge, as does every member of
\(\mathcal{E}_k\) for \(k\ge 3\). In view of this observation and Theorem~\ref{thm:main},
it is natural to seek sharper upper bounds on the total
\(k\)-clique isolation number of graphs with higher
vertex-connectivity or edge-connectivity.

\begin{problem}
	Let $k,\ell\geq 2$ be integers.
	Determine the sharp upper bounds on $\iota_t(G,k)$
	for $\ell$-connected graphs and for
	$\ell$-edge-connected graphs of order $n>k+2$.
\end{problem}

%

\vspace{3mm}
\noindent{\Large\bf Acknowledgments}
\vspace{3mm}

This work was supported by the National Natural Science Foundation of China (No. 12601669), the Natural Science Foundation of Zhangzhou (No. ZZ2026J52), and the President's Fund of Minnan Normal University (No. KJ2026003).

\vspace{3mm}
\noindent{\large\bf Data availability}
\vspace{3mm}

No data was used for the research described in the article.

\end{document}